\documentclass[11pt,a4paper]{article}

\usepackage[margin=25mm]{geometry}
\usepackage{amsmath,amssymb,amsthm}

\usepackage[hidelinks]{hyperref}

\hypersetup{
  pdftitle={An unconditional upper bound for domination in the four-token graph of K(2,m)},
  pdfauthor={Vaibhav Suvagiya},
  pdfkeywords={token graph, domination number, Turan system}
}

\newtheorem{theorem}{Theorem}
\newtheorem{lemma}{Lemma}
\newcommand{\F}{\mathcal{F}}
\newcommand{\Pairs}{\mathcal{P}}
\newcommand{\floor}[1]{\left\lfloor #1\right\rfloor}
\newcommand{\ceil}[1]{\left\lceil #1\right\rceil}

\title{An unconditional upper bound for domination\\
       in the four-token graph of \(K_{2,m}\)}
\author{Vaibhav Suvagiya}
\date{28 November 2026}

\begin{document}
\maketitle

\begin{abstract}
Ben\'itez-Bobadilla, Contreras-Mendoza, G\'omez-Galicia and
Trujillo-Negrete obtained an upper bound for the domination number of
\(F_4(K_{2,m})\) in terms of two exact Tur\'an numbers, conditional on
the exact form of Tur\'an's \((4,3)\)-conjecture. The same
bound holds unconditionally for every \(m\ge 6\). The proof shows that
the pairs missed by a minimum \((m,4,3)\)-Tur\'an family can all be placed
in one part of a balanced bipartition.
\end{abstract}

\section{The four-token bound}

The vertices of the four-token graph \(F_4(G)\) are the four-element
subsets of \(V(G)\). Two configurations are adjacent when one can be
obtained from the other by moving a single token along an edge of \(G\)
to an unoccupied vertex. Write \(\gamma(G)\) for the minimum size of a
dominating set, so every vertex of \(G\) lies in the set or has a neighbor in it.
For integers \(m\ge s\ge r\), let \(T(m,s,r)\) be the least size of a
family of \(r\)-subsets of \([m]=\{1,\ldots,m\}\) such that every
\(s\)-subset contains a member.

Ben\'itez-Bobadilla et al.~\cite[Theorem~1.4 and Section~3.2]{token}
give an unconditional upper bound of
\(T(m,4,3)+\tfrac{5}{12}m^2+O(m)\). They also obtain the following
stronger bound if Tur\'an's classical construction has minimum size.
The contribution here is to verify their compatibility criterion for two
minimum Tur\'an families without this assumption.

\begin{theorem}\label{thm:main}
For every integer \(m\ge 6\),
\[
  \gamma\bigl(F_4(K_{2,m})\bigr)
  \le T(m,4,3)+T(m,3,2)
  = T(m,4,3)+\floor{\frac{(m-1)^2}{4}}.
\]
\end{theorem}

The improvement concerns the upper bound on the additive term:
its quadratic coefficient drops from \(5/12\) to \(1/4\). The leading
term \(T(m,4,3)\) is left unevaluated. For \(m=6,7,8\) the bound
gives \(12,21,32\), respectively, while the exact domination numbers
reported in \cite[Section~3.2]{token} are \(12,19,30\).

\section{Pairs missed by a minimum family}

Fix a family \(\F\subseteq\binom{[m]}{3}\) of size \(T(m,4,3)\) such
that every four-set contains a member. Call a pair \emph{uncovered} if
it lies in no member of \(\F\). Write \(d(x)\) for the number of
members containing \(x\).

\begin{lemma}\label{lem:exchange}
If \(\{x,y\}\) is uncovered, then \(d(y)-d(x)\le m-3\).
\end{lemma}

\begin{proof}
Delete the \(d(y)\) triples that contain \(y\). For each
\(\{x,u,v\}\in\F\), insert \(\{y,u,v\}\). Fix one
\(z_0\in[m]\setminus\{x,y\}\) and insert \(\{x,y,z\}\) for every
\(z\in[m]\setminus\{x,y,z_0\}\).

A four-set avoiding \(y\) retains its original cover. For a four-set
containing \(y\) but not \(x\), replace \(y\) by \(x\). A covering
triple of the resulting four-set either avoids \(x\) and still works,
or contains \(x\) and has a copy through \(y\). Finally, a four-set
containing both \(x\) and \(y\) has at least one other vertex different
from \(z_0\). Thus the new family covers every four-set. It adds at
most \(d(x)+m-3\) triples, so minimality gives the claim.
\end{proof}

\begin{lemma}\label{lem:support}
The uncovered pairs together use at most \(\ceil{m/2}\) vertices for
every \(m\ge 6\).
\end{lemma}

\begin{proof}
Two disjoint uncovered pairs would form a four-set in which every
triple contains one of the pairs. Hence the uncovered pairs are
pairwise intersecting. If they do not all share a vertex, they form a
triangle: given \(\{x,a\}\) and \(\{x,b\}\), the only pair meeting both
and avoiding \(x\) is \(\{a,b\}\), and no fourth pair can meet all
three. A triangle uses three vertices, which suffices since \(m\ge 6\).
The empty family also satisfies the claim.

Suppose, then, that the uncovered pairs form a star with center \(x\).
If the conclusion fails, the star has at least \(\ceil{m/2}\) leaves.
Choose a leaf \(y\), put \(R=[m]\setminus\{x,y\}\), and write
\(r=|R|=m-2\). At most \(\floor{r/2}\) vertices of \(R\) are not
leaves of the star. Partition \(R=A\sqcup B\) so that
\(|A|=\floor{r/2}\), \(|B|=\ceil{r/2}\), and \(A\) contains all
these vertices.

A selected triple through \(x\) must use two vertices of \(A\), giving
\(d(x)\le\binom{|A|}{2}\). For each pair \(\{u,v\}\subseteq R\)
meeting \(B\), the four-set \(\{x,y,u,v\}\) must be covered by
\(\{y,u,v\}\): a triple containing \(x\) would contain an uncovered
pair. Thus \(d(y)\ge |A||B|+\binom{|B|}{2}\). Since
\(|B|\ge |A|\), it follows that \(d(y)-d(x)\ge |A||B|\).
Both parts have size at least two, so
\[
  |A||B|-(m-3)=(|A|-1)(|B|-1)>0.
\]
This contradicts Lemma~\ref{lem:exchange}.
\end{proof}

\begin{proof}[Proof of Theorem~\ref{thm:main}]
By Lemma~\ref{lem:support}, there is a balanced bipartition of \([m]\)
with all uncovered pairs inside the larger part (either part when
\(m\) is even). Let \(\Pairs\) be the family of pairs internal to the
two parts. Every triple contains a member of \(\Pairs\), and every
pair outside \(\Pairs\) is contained in a member of \(\F\).

Mantel's theorem gives \(|\Pairs|=T(m,3,2)\): the complement of any
pair family meeting every triple is triangle-free, and the complement
of \(\Pairs\) is a balanced complete bipartite graph. Thus
\[
 |\Pairs|=\binom{m}{2}-\floor{\frac{m^2}{4}}
         =\floor{\frac{(m-1)^2}{4}}.
\]
The compatibility criterion of \cite[Theorem~1.4]{token} applied to
\(\F\) and \(\Pairs\) now gives
\(\gamma(F_4(K_{2,m}))\le |\F|+|\Pairs|\), as required.
\end{proof}

\paragraph{Related work.}
Han, Siegel and Roth~\cite[Theorem~13]{single} proved that
the single-exclusion number \(S(m,3)\) equals \(T(m,4,3)\) for \(m\ge6\).
In their definition, a triple covers a pair when it contains exactly
one of its vertices. Here the compatibility condition requires each
cross-part pair to have both vertices in a selected triple.

\end{document}